\documentclass[11pt]{article}
\usepackage[T1]{fontenc}
\usepackage{lmodern}
\usepackage[letterpaper,top=1.06in,bottom=1.03in,left=1.08in,right=1.08in,headheight=15pt]{geometry}
\usepackage{amsmath,amssymb,amsthm,mathtools,booktabs,array,microtype}
\usepackage[dvipsnames]{xcolor}
\usepackage{fancyhdr}
\definecolor{ink}{RGB}{23,61,82}
\definecolor{slate}{RGB}{69,85,94}
\usepackage[colorlinks=true,linkcolor=ink,citecolor=ink,urlcolor=ink,
  pdftitle={Parameter degrees for binary forms and the minimal lists for octavics},
  pdfauthor={Bing Han},bookmarksnumbered=true]{hyperref}
\usepackage[nameinlink,capitalize,noabbrev]{cleveref}
\crefname{proposition}{Proposition}{Propositions}
\crefname{lemma}{Lemma}{Lemmas}
\crefname{corollary}{Corollary}{Corollaries}
\crefname{example}{Example}{Examples}
\crefname{remark}{Remark}{Remarks}
\newtheorem{summarythm}{Theorem}

\newtheorem{theorem}{Theorem}[section]
\newtheorem{proposition}[theorem]{Proposition}
\newtheorem{lemma}[theorem]{Lemma}
\newtheorem{corollary}[theorem]{Corollary}
\theoremstyle{definition}
\newtheorem{example}[theorem]{Example}

\newcommand{\C}{\mathbb C}
\newcommand{\N}{\mathbb N}
\newcommand{\Z}{\mathbb Z}

\newcommand{\ang}[1]{\langle #1\rangle}
\newcommand{\one}{\mathbf 1}
\newcommand{\hs}{\mathcal H}
\newcommand{\spc}{\operatorname{Spec}}
\newcommand{\ud}{\operatorname{udenom}}
\newcommand{\SL}{\mathrm{SL}_2}

\newcommand{\rk}{\operatorname{rank}}

\newcommand{\sm}{\setminus}
\newcommand{\sym}{\operatorname{Sym}}

\newcommand{\dd}{\mathbf d}

\newcommand{\diag}{\operatorname{diag}}

\allowdisplaybreaks
\begin{document}
\thispagestyle{plain}
\begin{center}
{\Large\bfseries\color{ink} Parameter degrees for binary forms\\[3pt]
and the minimal lists for octavics\par}
\medskip
{\large Bing Han\par}
{\small University of Michigan, Ann Arbor, Michigan, USA\quad
\texttt{binghan@umich.edu}\par}
\end{center}
\begin{abstract}
For the invariant ring of a complex binary form of order $n\ge3$,
we determine which lists of $n-2$ degrees occur for homogeneous
systems of parameters once all degrees are at least $4n^3$.
The universal denominator must divide the product of the
corresponding factors $1-t^{d_i}$, and this suffices.
We obtain the cubic bound by interpolating on labelled linear factors
and prove quadratic lower bounds for the least threshold.
This proves Conjecture~3.5 of Brouwer, Draisma and Popoviciu.
We also correct their Theorem~3.4(ii) and Propositions~6.11 and~6.12.
For binary octavics the threshold is seven, and the list
$(2,3,4,7,10,15)$ occurs without a multiple of six.
The general bounds and this example have proofs by hand.
A computer-assisted classification gives eleven minimal octavic lists.
\end{abstract}
\noindent{\small\textit{2020 Mathematics Subject Classification.}
Primary 13A50. Secondary 13D40, 14L24.}

\section{Parameter degrees and divisibility}\label{sec:profile}
Let $I_n=\C[\sym^n\C^2]^{\SL}$ with its ordinary polynomial grading.
For which positive integers $d_1,\ldots,d_{n-2}$ is $I_n$ finite
over the algebra generated by some homogeneous invariants of those
degrees? Such invariants form a homogeneous system of parameters
(hsop). We count degrees with multiplicity and ignore their order.

Let $U_n(t)$ be Derksen's universal denominator for $I_n$.
Every hsop degree list passes the test
\begin{equation}\label{eq:main-test}
             U_n(t)\mid\prod_{i=1}^{n-2}(1-t^{d_i}).
\end{equation}
Write $C_n$ for the least positive integer such that this test
suffices whenever $\min_i d_i\ge C_n$.

\begin{summarythm}[Cubic upper bound]
For every $n\ge3$ one has $C_n\le4n^3$.
\end{summarythm}
For fixed $n$ the existence of some threshold follows quickly from
finite generation, Dixmier's criterion and Derksen's fixed dimensions
(\cref{th:cutoff,th:bdp}). The effective bound comes from a stronger
statement. At every nonzero quotient point a degree $d\ge4n^3$
detects the point exactly when its scalar stabilizer has order dividing
$d$ (\cref{th:binarycut}). For comparison, the Jordan bound in
Kraft and Weyman's formulation \cite[Main Theorem 0.2]{KW} gives
generator degrees at most $2n^6$ for covariants, hence also for invariants
by taking order zero. Substitution in \cref{th:cutoff} gives only
$(2n^6-1)(2n^6-2)$.

\begin{summarythm}[Quadratic lower bounds]
Along even and odd orders, respectively,
$\liminf C_n/n^2\ge1/8$ and $\liminf C_n/n^2\ge1/12$.
\end{summarythm}
The obstruction in \cref{th:lower} is a complete list passing
\eqref{eq:main-test} that cannot cut a positive-dimensional subvariety
down to the vertex. A missing degree at one point alone would not suffice.

\begin{summarythm}[Octavics, computer-assisted]
One has $C_8=7$. There are exactly eleven minimal lists under the
addition rule of \cite[Lemma 6.1]{BDP}.
\end{summarythm}
The full criterion and the lists appear in \cref{cor:class,cor:lists}.
The first six thresholds are compared in \cref{sec:small}.

\subsection*{Corrections to Brouwer, Draisma and Popoviciu}
Conjecture~3.5 of \cite{BDP} asks for sufficiency of their divisibility
conditions at large degrees. They imply \eqref{eq:main-test}, so
Theorem~A answers that question affirmatively. Dixmier's conjecture in \cite[Conjecture~3.6]{BDP}
prescribes lists with small entries and is separate.

The necessity assertion in \cite[Theorem 3.4(ii)]{BDP} is false as
stated. When $4\mid n$, the count at each even divisor $e>2$ of
$n-2$ exceeds the exponent of $\Phi_e$ in $U_n$ by one.
This exponent is already in Derksen's formula \cite[\S6]{Der}.
Brouwer, Draisma and Popoviciu themselves note the smaller Hilbert
denominator after \cite[Proposition 4.1]{BDP}. The discrepancy alone
does not furnish an hsop. We locate the invalid gcd reduction after
\cref{prop:binaryb} and realize arbitrarily large lists missing all the
extra requirements simultaneously (\cref{th:bdp}).

For octavics, \cref{ex:analytic} gives a short example using classical
data alone. The correction to \cite[Proposition 6.11]{BDP} deletes
exactly the separate requirement of a multiple of six.
All thirteen lists of \cite[Proposition 6.12]{BDP} remain feasible.
Five remain minimal and six additional minimal lists occur.

\subsection{Conventions}
Let $R=\bigoplus_{d\ge0} R_d$ be a finitely generated commutative
graded algebra with $R_0=\C$. Put $X=\spc R$, $o=V(R_+)$ and $D=\dim X$.
We evaluate at closed complex points and take dimensions on the
underlying reduced varieties. Set
$\N=\{0,1,\ldots\}$. A degree list is a multiset of positive integers.
A homogeneous system of parameters (hsop) consists of $D$ homogeneous elements
of positive degrees over whose polynomial algebra $R$ is finite. Equivalently,
the elements cut out just $o$. Indeed, finite-dimensionality of the quotient
gives finite generation by lifting a homogeneous basis and inducting in degree.
Dimension then gives algebraic independence.

\subsection{Closed loci and the degree criterion}
The orbit monoid of $x$ for the scalar action \cite[Definition 5.1]{AH} is
\[
  S_x=\{d\in\N:f(x)\ne0\text{ for some } f\in R_d\}.
\]
Given homogeneous generators $z_1,\ldots,z_m$ of positive degrees
$a_1,\ldots,a_m$, we have
$S_x=\ang{a_i:z_i(x)\ne0}$. This follows by expanding in monomials.
Consequently only finitely many monoids occur and their exact strata
are constructible. Include $S_o=\{0\}$ and write $r_R(S)$ for the
dimension of the exact stratum, with $-\infty$ for an empty one.

For any additive submonoid $T\subseteq\N$ containing $0$, put
\begin{align}
 Z_R(T)&=\{x:S_x\subseteq T\}=V(z_i:a_i\notin T),\nonumber\\
 h_R(T)&=\dim Z_R(T)=\max_{S\subseteq T} r_R(S).
 \label{eq:profile}
\end{align}
We call $h_R$ the dimension profile. It takes the values $0$ at $\{0\}$
and $D$ at $\N$. For a list $\dd$, put $N_T(\dd)=\#\{i:d_i\in T\}$,
counting multiplicity. Write $\hs(R)$ for the set of hsop degree lists.

\begin{theorem}[Parameter degrees]\label{th:criterion}
For a list of length $D$ the following are equivalent.
\begin{enumerate}
\item $\dd\in\hs(R)$.
\item $N_S(\dd)\ge r_R(S)$ for every realized $S$.
\item $N_T(\dd)\ge h_R(T)$ for every $T$.
\end{enumerate}
In the third test it suffices to use the monoids generated by subsets of
$\{a_1,\ldots,a_m\}$. When the tests pass a general choice works.
\end{theorem}

\begin{proof}
On $Z_R(T)$ the parameters of degrees outside $T$ vanish identically.
The remaining equations must cut this cone down to the vertex. Every
irreducible component contains $o$ because the connected scalar group
preserves the components and contracts to $o$. The dimension theorem gives
(1)$\Rightarrow$(3). The maximum in \eqref{eq:profile} and monotonicity of
$N_T$ give (2)$\Leftrightarrow$(3).

For (2)$\Rightarrow$(1) take $\mathcal P=\prod_i R_{d_i}$.
Over a nonvertex stratum of dimension $r_R(S)$, the incidence of common
zeroes has fibers in $\mathcal P$ of codimension $N_S(\dd)$, one independent
linear condition for each active position. Its dimension is at most
$\dim\mathcal P$. The projection to $\mathcal P$ has fibers of dimension at least one
where nonempty, since they contain a punctured scalar orbit with finite
stabilizer. Thus even the closure of its image is proper. Take the
complement of the finite union of those closures. Finally replace $T$
by $\ang{a_i:a_i\in T}\subseteq T$. This keeps the closed locus and can
only decrease the left side of the test.
\end{proof}

This is Dixmier's incidence criterion \cite[Lemmas 5.1--5.2]{Dix},
also used in \cite[Proposition 5.1]{BDP}, organized by the nonvanishing
degrees at each point. The proof needs neither the Cohen--Macaulay
property nor irreducibility. For an algorithmic treatment of feasible
degree vectors and optimization see Kemper~\cite{Kemper}.
Dixmier's original Lemma 5.1 already permits prescribed subspaces.
For a useful formulation, replace each $R_{d_i}$ by a vector subspace
$E_i\subseteq R_{d_i}$ and stratify by the active positions $i$ with
$E_i(x)\ne0$. On each nonvertex stratum, dimension at most the number
of active positions is necessary and sufficient. Necessity follows on
its closure and sufficiency follows from the same incidence proof.

The degree monoid for a polystable form and its group of differences
are studied in \cite[Definition 3.3 and Theorem 3.4]{BI}.
Here we need uniformity over the quotient. In the finite test one
can discard rows of height zero and rows containing a smaller monoid
of equal height. We call the remaining rows compressed.

\subsection{Universal denominators and effective cutoffs}
Set $X[e]=X^{\mu_e}$ and $b_e=\dim X[e]=h_R(e\N)$. In particular
$b_1=D$. In the positive single grading Derksen's theorem
\cite[Theorem 1.10]{Der} gives
\[
 \ud(R,t)=\prod_{e\ge1}\Phi_e(t)^{b_e},
\]
where $\Phi_e$ is normalized to have constant term one. This is the
least common multiple of the reduced denominators of Hilbert series of
finitely generated graded modules. The reduced denominator for $R$ alone
can be smaller. If all $b_e$ are known, one retains the following test
at large degrees. For a related necessary count in the invariant
theory of finite groups see Zhang, Nan and Ma~\cite[Proposition 2.6]{ZNM}.

\begin{theorem}[Eventual equivalence and sharp generation bound]\label{th:cutoff}
There is a $C\ge1$ such that, for $D$ entries $d_i\ge C$,
\[
 \dd\in\hs(R)
 \iff \#\{i:e\mid d_i\}\ge b_e\quad(e\ge1)
 \iff \ud(R,t)\ \bigm|\ \prod_i(1-t^{d_i}).
\]
If the generator degrees are bounded by a positive integer $B$, one may take
\[
 C(B)=\max\{1,(B-1)(B-2)\}.
\]
For $B\ge3$ this bound is attained even among two-dimensional normal
hypersurface domains with an isolated singularity.
\end{theorem}

\begin{proof}
For any nonzero realized $S$, let $g=\gcd S$. Use the nonempty set of positive
generator degrees active on the stratum, divided by $g$. Let its minimum
and maximum be $m$ and $M$. Then $M\le B/g$ and it generates $S/g$. If $m=1$ there are no gaps. Otherwise $m<M$.
We recall the short argument for Schur's bound on the Frobenius number
\cite{Brauer}, \cite[(3.3)]{Strom}. In residues modulo $m$ the generators reach all classes. A shortest
path from zero needs at most $m-1$ additions, since no residue repeats.
Each class therefore has a representative at most $(m-1)M$.
A gap must be at most $(m-1)M-m$. All multiples of $g$ at least
$g(m-1)(M-1)$ belong to $S$. This cutoff is bounded by
$g(M-2)(M-1)\le (B-2)(B-1)$. On these degrees the test for $g\N$
implies the test for $S$. Necessity holds at every degree.
Cyclotomic factorization gives the final equivalence.

For sharpness put $p=B-1$, $q=B$ and use
\[
 R=\C[x,y,z]/(x^q-y^p-z^{pq}),\qquad
 (\deg x,\deg y,\deg z)=(p,q,1).
\]
The Jacobian vanishes only at the vertex. This connected hypersurface
is normal by Serre's criterion and hence a domain. Off $z=0$ the
monoid is $\N$, and on the punctured section it is $\ang{p,q}$.
Thus $b_e=0$ for $e>1$. Put $f=pq-p-q=C(B)-1$.
If $f=ip+jq$ with $i,j\ge0$, reduction modulo $p$ requires
$j\ge p-1$, which is impossible. The list $(f,f)$ passes all divisibility
tests and misses a curve. This also covers $B=3$, when $f=1$.
\end{proof}

The proof only needs the correct gcd at each nonvertex point. In particular,
if homogeneous functions of degrees at most $B$ separate closed points,
the same bound holds. Their nonvanishing degrees at $x$ have gcd $g$
exactly when $\mu_g$ is the scalar stabilizer, since separation detects
$\lambda x=x$. Their generated monoid lies in $S_x$.
More generally any proof of $S_x\cap[C,\infty)=(\gcd S_x)\N\cap[C,\infty)$
uniformly in $x\ne o$ suffices. It can be enough to check the retained
rows only.

\subsection{All minimal degree lists form a finite set}\label{sec:atoms}
For $D\ge1$ fix $D-1$ degrees that are completable. Among the positive rows left
after compression, call $T$ deficient if the partial count equals
$h_R(T)-1$. Every other row is already covered. The permissible final
degrees form the positive part of the intersection of the deficient
monoids, with empty intersection interpreted as $\N$. This re-proves
the addition rule of \cite[Lemma 6.1]{BDP}.

A feasible list is minimal under that rule, including taking multiples,
exactly when each entry is indecomposable in its completion monoid.
Indeed any reduction has a last addition. Every feasible list follows
from minimal ones by induction on the sum of the degrees.
Suppose each retained $T$ coincides with $(\gcd T)\N$ from $C$ on.
Let $L$ be the lcm of the retained gcds, or one if there are none.
An entry $d\ge 2C+L$ splits as $v+(d-v)$ with
$v=L\lceil C/L\rceil$. Both terms are at least $C$ and meet every
deficient row. Thus every minimal list has all entries less than
$2C+L$. For a faster preliminary filter, discard $d$ whenever it splits
in the intersection of \emph{all} retained monoids containing it.

\section{Binary forms and a divisibility conjecture}\label{sec:bdp}
Let $V_n=\sym^n\C^2$, $I_n=\C[V_n]^{\SL}$ and $X_n=\spc I_n$, with $n\ge3$.
Thus $\dim X_n=n-2$.
We use the affine quotient theorem and the binary-form stability
criterion \cite{GIT}. Each quotient point has a unique closed orbit
in its fiber. Away from the vertex its representative is either a
stable product of linear factors with every multiplicity less than $n/2$,
or, when $n=2h$, a nonzero multiple of $(XY)^h$ up to a change of variables.
For a nonzero closed representative $f$ define
\[
 \Gamma_f=\{\lambda\in\C^*:g f=\lambda f\text{ for some }g\in\SL\}.
\]
This is the scalar stabilizer of its image $x$. Hence it is cyclic of
order $\gcd S_x$. The center gives $nd$ even whenever $|\Gamma_f|\mid d$.

\subsection{Fixed dimensions and the precise exception}
The following exponents are Derksen's \cite[\S6]{Der}.
For $4\mid n$ his product is
\[
 U_n(z)=(1+z)(1-z^{n/2-1})(1-z^{n-1})
                 \prod_{j=2}^{n-3}(1-z^j).
\]
Compared with the product over $2,\ldots,n-1$ the change is a factor
$(1+z)/(1+z^{n/2-1})$. Since $n/2-1$ is odd, this removes precisely
one copy of each $\Phi_t$ with $t>2$ even and $t\mid n-2$.
We include a direct check by counting eigenspaces.
The quotient dimension gives $b_1$, and for odd $n$ the center
also gives $b_2$.

\begin{proposition}[Derksen, in cyclotomic form]\label[proposition]{prop:binaryb}
Write $b_e=\dim X_n^{\mu_e}$. Always $b_1=n-2$.
For odd $n$, $b_2=n-2$, $b_e=b_{2e}$ for $e$ odd, and
\[
 b_{2t}=\left\lfloor\frac{n-1}{t}\right\rfloor\qquad(t>1).
\]
For even $n$ and $t>1$,
\begin{equation}\label{eq:even}
 b_t=\left\lfloor\frac{n-1}{t}\right\rfloor+
 \one_{\{t=2,\ n\equiv2\bmod4\}}
 -\one_{\{4\mid n,\ t>2,\ 2\mid t,\ t\mid n-2\}} .
\end{equation}
\end{proposition}
\begin{proof}
For even $n$ use a primitive $t$-th root $\zeta$. For odd $n$ all
invariant degrees are even, so the assertions about $b_2$ and odd $e$
follow. Use a primitive $2t$-th root $\zeta$ in that case.
A nonvertex fixed point has $g f=\zeta f$ for a closed representative.
The semisimple part still acts by $\zeta$ and can be diagonalized as
$\diag(\lambda,\lambda^{-1})$. The allowed indices $0\le j\le n$
of $X^{n-j}Y^j$ satisfy $\lambda^{n-2j}=\zeta$.

For even $n=2h$ the order of $\lambda^2$ is $pt$ for some $p\ge1$.
The weights $h-j$ lie in one residue $pb\bmod pt$ with $(b,t)=1$.
Dividing by $p$ bounds their number by the maximum for $p=1$
on $[-h,h]$. For odd $n$ the order of $\lambda$ is $2pt$ and
$p$ is odd. The weights $n-2j$ lie in one residue $pb\bmod 2pt$ with
$(b,2t)=1$. Division by $p$ again gives a subset of the $p=1$ weights.
In each case every unit residue for $p=1$ is obtained by choosing a
suitable primitive root for $\lambda^2$ or $\lambda$.
There are only finitely many index subsets.

A space of $s$ allowed coefficients has image of dimension at most
$s-1$ since the diagonal torus acts with one-dimensional orbits away
from zero. A single allowed monomial is unstable. For $p=1$ and $s\ge2$
the allowed weights straddle zero strictly. Indeed, two of one sign
in the symmetric interval force a weight of the other sign by stepping
in the progression, and zero is excluded. The general form has endpoint
multiplicities less than $n/2$ and simple nonendpoint roots, since
the remaining factor is a general polynomial in a $t$-th power.
It is stable, with at least three distinct directions and finite
projective symmetry group. Its quotient fiber is a single orbit,
since an orbit having this three-dimensional orbit in its boundary
would have dimension greater than $\dim\SL=3$.
The generic fiber in the eigenspace has dimension one. Indeed let
$u$ be the noncentral diagonal operator defining this eigenspace.
For a fixed stable $f$ and $a\in\SL$ with $af$ in it,
$a^{-1}ua$ acts on $f$ by $\zeta$. Only finitely many such conjugates
are possible, since each lifts a projective symmetry of $f$.
Each such family of $a$ is a coset of a one-dimensional centralizer.
This proves equality for the maximum count minus one.

To evaluate the maximum write $n=kt+r$, $0\le r<t$. The admissible
indices are a single residue modulo $t$. The largest count is $k+1$
if an admissible first index lies in $[0,r]$, and $k$ otherwise.
For odd $n$ we need $\gcd(n-2j,t)=1$. If $r=0$, the first index zero
fails. For odd $r$ choose $j=(r-1)/2$, and for positive even $r$ choose
$j=r/2-1$ since then $t$ is odd. This gives the claimed exponent.

For even $n$, count odd weights in $[-h,h]$ directly when $t=2$.
For $t>2$ require $\gcd(h-j,t)=1$. When $r=0$ there is no admissible
index at zero, as $t/\gcd(t,2)>1$. When $r$ is odd, $t$ is odd and
$j=(r-1)/2$ works. For positive even $r$ try $j=r/2-1$, giving
$h-j=kt/2+1$. This is a unit unless $k$ is odd and $t\equiv2\bmod4$.
In that case $j=r/2-2$ works if $r\ge4$, since $kt/2+2$ is odd and
coprime to $t/2$. For $r=2$ the three candidates are $kt/2+1,kt/2,kt/2-1$.
None is a unit. This exception is exactly the subtracted case in
\eqref{eq:even}. The count with one index gives dimension zero.
\end{proof}

In the last step of \cite[Theorem 3.4(ii), p.~955]{BDP}, the
minimality of $j$ gives $\gcd(n-2i,2t)>2$ for $0\le i<j$.
Replacing $n$ by its remainder $r$ modulo $t$ need not preserve this
inequality when $k$ is odd. For $(n,t)=(8,6)$ the first unit among
$4-i$ modulo six occurs at $j=3$. Already at $i=0$ we have
$\gcd(8,12)=4$ but $\gcd(2,12)=2$. Thus the valid bound in
\cite[Lemma 3.3(ii)]{BDP} is $\lfloor(8-3)/6\rfloor=0$ here,
whereas their Theorem~3.4(ii) requires one multiple of six.

\begin{theorem}[Large degrees for binary forms]\label{th:bdp}
For each fixed $n\ge3$ the sufficient condition in
\cite[Conjecture 3.5]{BDP} holds. More precisely, if each of $n-2$
positive degrees is at least $4n^3$, the exact necessary and sufficient
conditions are the divisibilities of \cref{prop:binaryb}, with at least
$b_e$ entries divisible by $e$ for every $e$.
When $4\mid n$ and $n\ge8$, there are arbitrarily large hsop lists
with exactly one fewer multiple than required by
\cite[Theorem 3.4(ii)]{BDP} at \emph{all} exceptional indices in
\eqref{eq:even} simultaneously.
\end{theorem}
\begin{proof}
For existence of a threshold use \cref{th:cutoff,prop:binaryb}.
The conditions of \cite[Theorem 3.4]{BDP} imply all the required
inequalities. The explicit threshold follows from \cref{th:binarycut}
below, independently of generation bounds. Indeed for each nonzero
realized $S$ with $g=\gcd S$ it gives
$N_S(\dd)=N_{g\N}(\dd)\ge b_g\ge r_R(S)$ in this range.

For the last claim start with the $n-2$ entries
\[
  2,3,\ldots,n-3,\quad n/2-1,\quad 2(n-1).
\]
Relative to $2,\ldots,n-1$, the degree $n-2$ has been halved and $n-1$
doubled. At odd moduli no counts fall. At modulus two the loss is restored.
At each exceptional even $t>2$ the loss is one and no gain occurs since
$\gcd(t,2(n-1))=2$. There are no other losses. Multiply all entries by
an arbitrarily large integer coprime to $n!$ to preserve all relevant
counts and apply the threshold.
\end{proof}

\paragraph{The reduced denominator.}
The argument uses only the universal denominator. If one invokes
Theorem~1 of Smith's preprint \cite{Smith}, the reduced denominator
of the Hilbert series $P_n(t)$ of $I_n$ equals $U_n(t)$.
Under that identification the test for $d_i\ge4n^3$ is equivalently
$P_n(t)\prod_i(1-t^{d_i})\in\Z[t]$. No result below depends on this
identification.

\subsection{A cubic cutoff without generators}\label{sec:interpolate}
We prove a pointwise assertion, which is stronger than a threshold for
hsop lists. All degrees below are ordinary polynomial degrees on $V_n$,
except where multidegrees in labelled vectors are specified.

\begin{lemma}[An ordered pair of directions]\label[lemma]{lem:four}
Let $\mathcal D$ consist of $r\ge3$ distinct lines in $\C^2$. Fix nonzero
representatives and write $[u,v]=\det(u,v)$. For distinct $a,b\in \mathcal D$
define $m=r-2$ and
\begin{equation}\label{eq:pairform}
 Q_{ab}(X,Y)=\prod_{v\in \mathcal D\sm\{a,b\}}([a,v]X+[b,v]Y)
       =\sum_{j=0}^{m}q_j X^{m-j}Y^j .
\end{equation}
Representatives are implicit in brackets. There is an ordered pair with
support $U=\{j:q_j\ne0\}$ maximal by inclusion among the pairs, such that
$0,1\in U$ and every $j\in U$, $j\ge2$, is a sum of four elements of
$U\cap[0,j-1]$, allowing zero and repetition.
\end{lemma}
\begin{proof}
Fix $a$ and let $b$ vary. In the product over $v\ne a$ with $b$
replaced by a variable $w$, the coefficient of $X^{r-1-j}Y^j$ is a
homogeneous polynomial of degree $j$ in $w$, nonzero at $w=a$ by the
binomial theorem. At $w=b$ it is $[a,b]q_j$. Hence at most $j$ choices
of $b$ lose index $j$. The mean of $\sum_{j\in[1,m]\sm U}1/j$
is at most $m/(m+1)<1$. Choose a pair with this sum below one and
enlarge its support to a maximal realized one. The bound persists.

For $1\le t\le m$, let $c=|U\cap[1,t]|$. If $t\ge3c+1$, the missing
harmonic mass is at least $\sum_{i=c+1}^{3c+1}1/i\ge1$.
The latter sum starts at one and is nondecreasing in $c$. Increasing
$c$ by one deletes $1/(c+1)$ and adds three reciprocals of sum
at least $3/(3c+3)$ by convexity.
Thus $c\ge t/3$, and in particular $1\in U$.
In $[1,t]$ each gap following $u\in U$, including $u=0$, contains
at least one third of its length in $u+U$, by the same prefix bound.
Consequently $U+U$ occupies at least $c+(t-c)/3\ge5t/9$ positions.
Taking $t=j-1$, this set meets its reflection about $j/2$ in
$[1,j-1]$. The two positive summands obtained give four elements of
$U$ smaller than $j$.
\end{proof}

Here is the reason for using four summands. Say that two coefficient
lists are equivalent if $q'_j=c\,v^j q_j$ for some $c,v\in\C^*$.
This relation is independent of the representatives in \eqref{eq:pairform}.
For a fixed reference pair as in \cref{lem:four}, each inequivalent
ordered pair can be excluded by one polynomial in the coefficients
that is nonzero at the reference pair. Its monomials have equal
ordinary degree at most four and equal sum of subscripts.
Indeed a missing reference index gives a single coefficient.
Otherwise maximality forces equal supports. If all the ratios
\[
 \frac{q_j q_0^3}{q_{u_1}q_{u_2}q_{u_3}q_{u_4}},
 \qquad j=u_1+u_2+u_3+u_4,\quad u_i<j,\quad j\in U,\ j\ge2,
\]
for one such choice per $j$ coincide, induction from $0,1$ gives
equivalence. A differing ratio yields a binomial by clearing denominators
against the value for the pair to be excluded.

\begin{theorem}[Pointwise detection]\label{th:binarycut}
Let $x\in X_n$ be different from the vertex and let $f$ represent
the unique closed orbit over $x$. For any integer $d\ge4n^3$,
\[
       d\in S_x\quad\Longleftrightarrow\quad |\Gamma_f|\mid d.
\]
\end{theorem}

We first treat a stable representative $f=v_1\cdots v_n$. A direct
average of bracket products might cancel. We construct a product
nonzero at the given tuple that eliminates all permutations except
those induced on its directions by projective symmetries. We then
equalize the label degrees using more brackets. The scalar stabilizer
ensures that every surviving term has the same value.

Let $\mathcal D$ be the set of $r\ge3$ distinct directions. Number one label
from each class first, with labels $1,2$ chosen by \cref{lem:four}.
Evaluate polynomials in labelled vectors $w_i$ on permutations
$w_i=v_{\pi(i)}$. A permutation survives a test if the test is
nonzero there. All tests below are multihomogeneous polynomials in
brackets and preserve the identity permutation. Costs are total
degrees in all $n$ vectors, so each bracket costs two.

\begin{lemma}[Direction classes]\label[lemma]{lem:classes}
With cost $(2n-r)(r-1)$ one can force every survivor to preserve
the equivalence relation of lying on the same line.
\end{lemma}
\begin{proof}
Multiply all brackets $[w_i,w_j]$ with $i<j\le r$.
For each nonrepresentative label also multiply its brackets with the
$r-1$ representatives outside its own original class. This product
is nonzero at the original tuple. On a permutation of that tuple
it can survive only if the representative directions are distinct
and every other label follows its own representative. There are $\binom r2+(n-r)(r-1)$ brackets.
\end{proof}

\begin{lemma}[The ordered pair]\label[lemma]{lem:ordered}
After \cref{lem:classes}, at additional cost at most
$8(r-2)r(r-1)$, one can force the set of directions with its two
ordered anchors to be projectively equivalent to the reference set
with its anchors.
\end{lemma}
\begin{proof}
Use \eqref{eq:pairform} on the first $r$ labels with anchors $1,2$.
Rescaling the anchors by $\alpha,\beta$ and the other representatives
by $\gamma_3,\ldots,\gamma_r$ multiplies $q_j$ by
$\alpha^{m-j}\beta^j\prod_{i=3}^r\gamma_i$. The tests following
\cref{lem:four} are therefore multihomogeneous, of total degree
at most $8m$. A test excludes the same ordered pair for every
choice of labels representing its directions.
Multiply one test for each of the at most $r(r-1)$ ordered pairs in $\mathcal D$ inequivalent to the
reference. Every surviving permutation now has equivalent coefficients.
To see the geometric meaning, use the normalized projective coordinate
\begin{equation}\label{eq:normalized}
 C_i(w)=\big(q_1[w_1,w_i],\ q_0[w_2,w_i]\big).
\end{equation}
Its two entries have the same multidegree. Away from the two anchors
the ratios of second to first are the values
$([w_2,w_i]/[w_1,w_i])/(q_1/q_0)$. Indeed $q_1/q_0$ is the sum
of the unnormalized ratios. Equivalence of the coefficient lists
multiplies the unnormalized ratios by one common scalar, by factorization.
Thus the normalized sets of directions coincide, and the two anchors
have the same two fixed coordinates.

The coordinates in \eqref{eq:normalized} are a projective change
of variable since the anchors are distinct and $q_0q_1\ne0$.
This proves the assertion.
\end{proof}

\begin{lemma}[The remaining labels]\label[lemma]{lem:labels}
After \cref{lem:ordered}, at additional cost at most
$2(r-1)(r-3)+4(r-3)(r-4)$, one can force every surviving permutation
to be induced on all labels by one projective map on directions.
\end{lemma}
\begin{proof}
For each of the $r-3$ wrong nonanchor values for label 3 multiply a
linear form in $C_3(w)$ vanishing on it. These factors have total
degree $2(m+1)(r-3)$. Survivors now have the same three normalized
anchor values as the reference. To test each label $4,\ldots,r$ we
can use lower degree coordinates
\[
  ([w_1,w_i][w_2,w_3],\ [w_2,w_i][w_1,w_3]).
\]
These are projective coordinates normalized by the first three points,
so the possible values are the same as on the reference set.
Kill the $r-4$ wrong remaining values for each such label by linear
forms. This costs $4(r-3)(r-4)$, interpreted as zero for $r=3$.
Every surviving permutation is consequently induced on directions
by a single projective automorphism, also for the repeated labels.
\end{proof}

\begin{proof}[Proof of \cref{th:binarycut}]
Necessity follows by evaluating a nonvanishing invariant at $\lambda f$
for $\lambda\in\Gamma_f$. Conversely, suppose $|\Gamma_f|\mid d$.
For the stable case take the three tests of
\cref{lem:classes,lem:ordered,lem:labels}. Only the second contributes
a cubic term, since it can require a test of linear cost at each of
quadratically many ordered pairs. The product $B$ of all tests is invariant, multihomogeneous and
nonzero at $(v_i)$. Its total degree $\tau$ satisfies
\begin{align*}
 \tau&\le (2n-r)(r-1)+8(r-2)r(r-1)
       +2(r-1)(r-3)+4(r-3)(r-4)\\
  &\le 8n(n-1)(n-2)+7n^2\le8n^3.
\end{align*}

If $B$ has multidegree $(\delta_i)$, then $\delta_i\le \tau/2\le4n^3$:
each term is a product of $\tau/2$ brackets and each bracket uses a given
label at most once. Thus $d-\delta_i\ge0$. The total residual degree
$nd-\tau$ is even by the center. For a direction class of size $a<n/2$
we claim $(n-2a)d\ge \tau$. This is immediate if $n-2a\ge2$.
Otherwise $a=(n-1)/2$, so $r\le n-a+1=(n+3)/2$. The first bound on
$\tau$ above gives, for $n\ge5$,
\[
  \tau\le (n-1)(n+1)(n+3)+7n^2
      <n^3+10n^2\le4n^3.
\]
For $n=3$ the first bound with $r=3$ gives $\tau\le54$.
Consequently each class needs at most $ad\le(nd-\tau)/2$ residual units.
Pair residual units in different classes,
using a bracket for each pair. This is possible by arranging the units
in consecutive class blocks around a circle and pairing opposite
positions. The padded product $F$ stays nonzero at $(v_i)$.

For any surviving permutation $\pi$, lift the projective map to
$g\in\SL$. Write $g v_i=c_i v_{\pi(i)}$. Then
$\lambda=\prod_i c_i$ belongs to $\Gamma_f$, so
\[
 F(v_{\pi(1)},\ldots,v_{\pi(n)})=\lambda^{-d}F(v_1,\ldots,v_n)
                                  =F(v_1,\ldots,v_n).
\]
All nonzero terms are identical and the identity survives.
The sum over permutations descends to an invariant of degree $d$ on
$V_n$. Indeed pullback along multiplication is equivariant and injective
by factorization. Both degree-$d$ forms on $V_n$ and symmetric polynomials
of multidegree $(d,\ldots,d)$ on the labels have dimension
$\binom{n+d}{n}$, the latter by counting multisets of $n$ degree-$d$
monomials on $\C^2$.

\smallskip\noindent
\emph{The two-direction case.}
For $n=2h$ with two classes of size $h$, take a cycle alternating
between them and add $d-2$ copies of a perfect matching between the
classes. The product of the corresponding brackets has multidegree
$(d,\ldots,d)$. Its connected bipartite graph forces every surviving
permutation to preserve or interchange the two classes. Such a permutation
is again projective on directions. The same symmetrization applies.
\end{proof}

\begin{example}[A quintic with a repeated factor]
Take the labelled vectors
\[
 v_1=v_5=(1,0),\quad v_2=(0,1),\quad v_3=(1,1),\quad v_4=(3,1).
\]
Multiply $\prod_{1\le i<j\le4}[w_i,w_j]$ by
$[w_5,w_2][w_5,w_3][w_5,w_4]$. This first test has multidegree $(3,4,4,4,3)$.
For anchors $1,2$ the polynomial is $(X-Y)(X-3Y)$.
For the six unordered pairs $12,13,14,23,24,34$ the ratios
$q_1^2/(q_0q_2)$ are respectively
\[
 16/3,\quad -1/2,\quad 25/6,\quad 25/6,\quad -1/2,\quad 16/3 .
\]
Reversal preserves the ratio. Thus two factors suffice for the
second test, $(2q_1^2+q_0q_2)(6q_1^2-25q_0q_2)$, with multidegree
$(4,4,4,4,0)$. In the coordinates of \eqref{eq:normalized} the
nonanchors have ratios $1/4,3/4$. Writing $C_3=(a,b)$, use $4b-3a$
to select the first. The last label among the four representatives
is now forced. This test adds $(2,1,2,1,0)$.

The product has multidegree $(9,9,10,9,3)$. For $d=16$, multiply by
$[w_1,w_2]^7[w_5,w_3]^6[w_5,w_4]^7$.
Only the two permutations of the identical vectors in positions
$1,5$ survive, since the repeated direction fixes the first anchor
and the ratio table then forces the second. The numbers of survivors are $12,4,2$ after the three
tests and $2$ after padding. With the displayed bracket order, both
terms equal $-35280$. Thus degree $16$ suffices here, well below
$4\cdot5^3$.
\end{example}

\subsection{A quadratic obstruction for the hsop threshold}\label{sec:lower}
Recall that $C_n$ is the least cutoff for \eqref{eq:main-test}.
These examples pass even the stronger divisibilities in
\cite[Theorem 3.4]{BDP}. They concern the actual list problem, since a
large gap at just one point could be masked by some other obligatory entry.

\begin{theorem}\label{th:lower}
For $n=2h$ with $h\ge4$ and $n=2h+1$ with $h\ge5$, respectively,
\begin{align*}
 C_{2h}&> h^2-h-1-\lfloor h/2\rfloor(h+1),\\
 C_{2h+1}&>2\big(q(h+1)+1\big),\qquad
 q=\left\lfloor\frac{h-2-\lfloor2h/3\rfloor}{2}\right\rfloor.
\end{align*}
The two right sides are $n^2/8+O(n)$ and $n^2/12+O(n)$,
respectively.
\end{theorem}
\begin{proof}
For $2h$ take the three-dimensional linear space of forms supported
at indices $0,1,h+1$, i.e.\ the monomials $X^{2h-j}Y^j$ at these indices.
Its quotient image has dimension two. Indeed the general member has
a unique repeated direction of multiplicity $h-1$ at infinity in
$u=Y/X$, and $h+1$ simple finite roots with mean zero.
Simplicity holds generically by setting all intermediate coefficients
to zero. These forms are stable. A projectivity between two general
members must be affine and must preserve the mean, hence is a dilation.
The general orbit intersection has dimension one.
The diagonal weights divided by two are $h,h-1,-1$. On restriction
an invariant of degree $d$ has only weight-zero monomials, so it
vanishes identically unless $d\in\ang{h,h+1}$.

Put $F=h^2-h-1$, a gap of this monoid, as in \cref{th:cutoff}.
For each $2\le t\le h-1$ there is a gap $d_t$ divisible by $t$ with
$d_t\ge F-\lfloor h/2\rfloor(h+1)$. To see this, reach the residue
$F\bmod t$ by at most $\lfloor h/2\rfloor$ additions of $h,h+1$.
If $h\equiv0,-1\bmod t$, then $t\le(h+1)/2$ and $t-1$ steps suffice.
Otherwise, until all residues are covered, adding $\{0,h,h+1\}$
expands a nonempty subset by at least two, or fills the group.
Indeed the union of the two translates by $h,h+1$ grows by the
number of cyclic runs of the subset. If there is just one run and
the enlarged run is still proper, it can contain the original interval
only when $h\equiv0,-1$. Thus $\lceil(t-1)/2\rceil$ steps suffice.
Subtract the sum so obtained from $F$. The positive difference is a
gap because the sum belongs to the monoid.

Use a list with entries $(2h)!$, $F$, and two copies of $d_t$ for
each $t=2,\ldots,h-1$. For any $2\le e\le2h-1$ there are at least
$1+2\lfloor(h-1)/e\rfloor\ge\lfloor(2h-1)/e\rfloor$ multiples of $e$.
For $h$ odd the bound at two is $h$ as required.
Only the factorial can hit the two-dimensional image, which is impossible.

For $2h+1$ take indices $0,1,2,h+1$. The unique repeated direction
now has multiplicity $h$. Again the finite roots have mean zero,
so the image has dimension three by the same fiber argument.
The weights are $2h+1,2h-1,2h-3,-1$, forcing the degree into
$2\ang{p,p+1,p+2}$ with $p=h-1$. Put $s=\lfloor 2h/3\rfloor$.
The gap interval for the undoubled monoid
\[
   q(p+2)<d<(q+1)p
\]
has $p-2q-1\ge s$ integer positions. A sum of at most $q$ terms
is too small and a sum of more than $q$ terms is too large.
Pick a multiple of each $t=2,\ldots,s$ in this interval, double it
and take three copies. Include two copies of $(2h+1)!$. Fill to
$2h-1$ slots with twice any integer in the interval. There is room
since $3s-1\le2h-1$. Both factorials are divisible by every
$2t$ below, using the factors $2,t$ for $t>2$ and $4$ for $t=2$.
All entries are even and the count at $2t$
for $2\le t\le2h$ is at least
$2+3\lfloor s/t\rfloor\ge\lfloor2h/t\rfloor$.
Indeed write $2h=3s+\epsilon$ and $s=ut+v$, with
$0\le\epsilon\le2$ and $0\le v<t$. Then $3v+\epsilon\le3t-1$.
Only two entries can hit the three-dimensional image.
Both obstructions follow from \cref{th:criterion} or directly by
cutting the closures of the images.
\end{proof}

For even order the leading term is $h^2/2$. For odd order
$q=h/6+O(1)$, giving $h^2/3+O(h)$. For $n=11,13,15,17,19$,
however, $q=0$ and the odd bound gives only $C_n>2$.

\section{The octavic case, including small degrees}\label{sec:oct}
Here $R=I_8$ and $\dim R=6$. We use the classical generation in
degrees $2$ through $10$ with one generator in each degree
\cite[Theorem 3]{Shioda}, also recorded in \cite[Theorem 1.17]{LR}
and \cite[\S6.6]{BDP}. No published numerical coefficients of the
relations are needed. We distinguish the short noncomputational
counterexample from the finite certificates for the full profile.

\subsection{Two counterexamples to the extra multiple of six}
\begin{example}[From classical data alone]\label[example]{ex:analytic}
The list $(2,3,4,7,10,15)$ occurs, although it has no multiple
of six. Take a classical hsop $p_2,\ldots,p_7$ and let
$Y=V_{X_8}(p_2,p_3,p_4,p_7)$. The map $(p_5,p_6)$ on $Y$ is finite
and surjective, by base change from the parameter map.
Thus $\dim Y=2$, and each of $R_{10},R_{15}$ cuts $Y$ to dimension
at most one since it contains a power of $p_5$.

Suppose both spaces vanish at a nonvertex point of $Y$.
Then $p_5=0$, $p_6\ne0$, and $p_6 R_9\subset R_{15}$ forces $R_9$
to vanish there. Set $R'=R/(p_2,p_3,p_4,p_5,p_7)$. By
Cohen--Macaulayness \cite{HR} and \cite[\S6.6]{BDP},
\[
 H_{R'}(t)=\frac{1+t^8+t^9+t^{10}+t^{18}}{1-t^6}.
\]
Multiplication by $p_6$ is injective and $R'_{10},R'_{16}$ both
have dimension one. Hence every $u\in R_8$ satisfies
$u^2\equiv p_6 v$ in $R'$ for some $v\in R_{10}$, so $u$ vanishes
at the point as well.

The parameters can replace the generators in degrees two through
seven. Inductively, $p_i$ has nonzero coefficient on the unique new
generator since it is independent of the preceding parameters.
Only degree six can now be nonzero among the generator degrees.
The point is therefore fixed by $\mu_6$, contradicting $b_6=0$
in \cref{prop:binaryb} since its scalar orbit has dimension one.
Thus the joint zero set on $Y$ is just the vertex. Together with
the two individual dimension bounds this gives the desired pair
by \cref{th:criterion} applied on $Y$ with the two restricted spaces.
\end{example}

An even smaller list has an explicit realization. Use unnormalized
transvectants
\[
 (a,b)_s=\sum_{j=0}^s(-1)^j\binom sj
   (\partial_X^{s-j}\partial_Y^j a)
   (\partial_X^j\partial_Y^{s-j} b).
\]
These are equivariant by contraction with the alternating tensor.
For the generic octavic $f$ define quartics $K,H,M,N,P,Q$ and an
octavic $G$ by
\[
 \begin{array}{llll}
 G=(f,f)_4,& K=(f,f)_6,& H=(K,K)_2,& M=(f,K)_4,\\
 N=(f,H)_4,& P=(G,K)_4,& Q=(G,H)_4 .
 \end{array}
\]
Write $a\cdot b$ for the transvectant of full common order, and put
\begin{align*}
 (J_2,\ldots,J_{10})=\big(&f\cdot f,\ f\cdot G,\ K\cdot K,\ K\cdot M,\
 K\cdot H,\\[-2pt]
 & M\cdot H,\ P\cdot H,\ N\cdot H,\ Q\cdot H\big).
\end{align*}

\subsection{Five exact identities}\label{sec:five}
We give the arithmetic input for both the explicit counterexample and
the classification. It consists of five integer relations. Only their
restrictions to $J_2=J_3=0$ are needed below. Define $z_i=J_i/s_i$.
For $4\le i\le10$ the positive scaling factors are
\[
 s_i=2^{8i-1}3^{\lfloor(5i-1)/2\rfloor}35^i.
\]
In particular $s_{10}=2s_5^2$. In a monomial string each digit $i$
denotes $z_i$ and $\mathtt A$ denotes $z_{10}$. For example
$[556]=z_5^2z_6$ and $[6\mathtt A]=z_6z_{10}$.

\begin{lemma}[Finite rank certificate]\label[lemma]{lem:relations}
The nine $J_i$ generate the ring. On the section $J_2=J_3=0$ the
following five expressions vanish:
\begingroup\small
\begin{align*}
 E_{16}={}&-972[4444]-4212[448]+357210[457]+1232[466]\\
           &-238140[556]+2016[6\mathtt A]-119070[79]+729[88],\\
 E_{17}={}&72[449]-204[467]+112[566]-162[7\mathtt A]+324[89],\\
 E_{18}={}&116640[4446]+157464[44\mathtt A]-25719120[459]-305208[468]\\
           &+17146080[567]-98000[666]-26244[8\mathtt A]+8573040[99],\\
 E_{19}={}&-1458[4447]+1944[4456]+1584[469]-4860[478]\\
           &-306180[559]-324[568]+306180[577]-1750[667]+2592[9\mathtt A],\\
 E_{20}={}&-551124[44444]-2480058[4448]+198404640[4457]+714564[4466]\\
           &-131351220[4556]+1284984[46\mathtt A]-64297800[479]-12400290[55\mathtt A]\\
           &-4286520[569]+24800580[578]-141750[668]+104976[\mathtt{AA}].
\end{align*}
\endgroup
\end{lemma}

\begin{proof}
Let $R_w$ denote the degree-$w$ invariants. Weight zero multiplicity
minus weight two multiplicity gives
\[
 \dim R_w=[u^w x^{4w}](1-x)\prod_{i=0}^8(1-ux^i)^{-1}.
\]
For each $w$ in the table, use the evaluation matrix of all monomials
of weight $w$ in $z_2,\ldots,z_{10}$ at $119$ integral octavics.
Here $s_2=3251404800$ and $s_3=27530294722560000$.
The following ranks modulo the prime $100003$ equal $\dim R_w$.
\[
\begin{array}{c|rrrrrrrrr|rrrrr}
 w&2&3&4&5&6&7&8&9&10&16&17&18&19&20\\ \hline
 \rk &1&1&2&2&4&4&7&8&12&47&54&71&80&102
\end{array}
\]
As an integer matrix with such a minor has rank at least $\dim R_w$
over $\mathbb Q$, the monomials span $R_w$ and evaluation is injective
on $R_w$ in characteristic zero. Generation through degree ten
suffices by the classical generator theorem. In each of the last five
weights the supplied integer coefficient vector has exactly zero
product with the evaluation matrix \emph{over the integers}. It is
therefore an identity in the invariant ring. Deleting the monomials
involving $z_2$ or $z_3$ gives precisely the displayed expressions.

The points are specified in \cref{sec:checks}.
Only the rank calculation is modular.
\end{proof}

\begin{proposition}[The entire pencil]\label[proposition]{prop:explicit}
For $\lambda\in\C$, the list
\[
 J_2,\quad J_3,\quad J_4,\quad J_7,\quad J_9,\quad J_{10}+\lambda J_5^2
\]
is an hsop if and only if $\lambda\notin\{0,-945/4\}$.
\end{proposition}
\begin{proof}
At a common zero of the first five put
$(u,v,w,Z)=(z_5,z_6,z_8,z_{10})$.
If $u\ne0$, then $E_{17}$ forces $v=0$, $E_{16}$ forces $w=0$,
and $E_{20}$ reduces to $Z(104976Z-12400290u^2)=0$.
Hence $Z/u^2$ is $0$ or $945/8$. Since $s_{10}=2s_5^2$, the ratio
$J_{10}/J_5^2$ is $0$ or $945/4$. If $u=0$ and the last parameter
also vanishes, then $Z=0$. Now $E_{16},E_{18}$ give $w=v=0$,
so all generators vanish. This proves sufficiency.
Conversely the forms
\[
       X^8+X^3Y^5,\qquad X^7Y+X^2Y^6
\]
both annihilate the first five parameters. Direct substitution in the
transvectants gives $J_5\ne0$ for each, and the two ratios are respectively
$0$ and $945/4$. These are nonvertex common zeroes for the exceptional
choices of $\lambda$. The constants refer to the unnormalized convention
above.
\end{proof}

\subsection{The whole dimension profile}
Set $A=\{2,\ldots,10\}$, $A_e=A\cap e\N$, and
\[
  (b_1,b_2,b_3,b_4,b_5,b_7)=(6,3,2,1,1,1),\qquad E=\{1,2,3,4,5,7\}.
\]
All other $b_e$ are zero.
\begin{theorem}[Octavic profile, finite certificate]\label{th:oct}
For every additive submonoid $T\subseteq\N$,
\begin{equation}\label{eq:oct}
      h_R(T)=\max\left(\{0\}\cup
            \{b_e-|A_e\sm T|:e\in E\}\right).
\end{equation}
\end{theorem}
\begin{proof}
Let $U=A\cap T$. In the embedding by the $J_i$, intersect $X_8[e]$
with the coordinate hyperplanes for $A_e\sm U$. This gives a subset
of $Z_R(T)$ of dimension at least $b_e-|A_e\sm U|$.

For the opposite bound, denote the right side by $h^*(U)$ and
$\kappa(U)=|U|-h^*(U)$. There are $79$ possible $U$, obtained by closing
the $512$ subsets of $A$ under addition up to ten. Let $Y_U$ be the
section obtained by setting $J_i=0$ for $i\notin U$.
For $U'\subseteq U$ we have $\dim Y_U\le \dim Y_{U'}+|U\sm U'|$.
Thus codimension in the corresponding coordinate space is
nondecreasing under inclusion. Also $\kappa$ is nondecreasing,
since every term in $h^*$ increases by at most $|U\sm U'|$. It suffices to check the $23$ sets with
$\kappa(U)>0$ and $\kappa(U')<\kappa(U)$ for every proper admissible $U'\subset U$.

Here is a short support check using \cref{lem:relations}. Write
$\mathtt A$ for index $10$ as before. The minimal sets, grouped
by $\kappa$, are
\[
\begin{array}{c|l}
 1 &6,\ 8,\ 9,\ \mathtt A\\
 2 &68,\ 6\mathtt A,\ 89,\ 8\mathtt A,\ 9\mathtt A,\ 478,\ 57\mathtt A,\ 679\\
 3 &89\mathtt A,\ 4789,\ 478\mathtt A,\ 567\mathtt A,\ 568\mathtt A,\
 569\mathtt A,\ 578\mathtt A,\ 579\mathtt A,\ 6789,\ 678\mathtt A,\ 679\mathtt A .
\end{array}
\]
None contains $2$ or $3$, and each has $|U|-\kappa(U)$ equal to zero or
one. For each nonempty $I\subseteq U$, consider points with
\emph{exactly} the coordinates in $I$ nonzero. Delete every monomial
whose string contains a letter outside $I$. A surviving expression
with only one term excludes this support. The following pseudocode
specifies the full finite check, also implemented in \texttt{exact.py}.
\begin{quote}\small
For each row set $U$ above and each nonempty subset $I$ of it,
count for each $E_w$ the strings supported in $I$. If none of the
five counts equals one, record $(I,|U|-\kappa(U))$.
\end{quote}
Among the $197$ subset tests, every recorded pair has second component
one. The distinct first components are
\[
 5,\quad 7,\quad 48,\quad 5\mathtt A,\quad 69,\quad
 478,\quad 48\mathtt A,\quad 68\mathtt A,\quad 567\mathtt A .
\]
We check that each has dimension at most one.
The singleton cases are immediate. For $48,5\mathtt A,69$ use the
nonzero binary equation $E_{16},E_{20},E_{18}$, respectively.

For $478$, equations $E_{19}$ and $E_{20}$ require $z_8/z_4^2$
to equal both $-3/10$ and $-2/9$. For $48\mathtt A$, $E_{18}$ forces
$z_8=6z_4^2$ and $E_{20}$ has nonzero quadratic coefficient in $z_{10}$.
For $68\mathtt A$, $E_{16}$ fixes $z_{10}$ as a nonzero constant
times $z_8^2/z_6$. Substitution into $E_{18}$ leaves a nontrivial
equation between $z_6^4$ and $z_8^3$. Finally, on $567\mathtt A$,
$E_{16}$ forces $z_{10}/z_5^2=945/8$, whereas $E_{17}$ and $E_{18}$
together force that ratio to be $3024/25$. This is impossible.
All divisions took place on the specified nonzero coordinates.
An optional check in \texttt{independent/check\_cuts.py} computes the
same 23 codimension bounds directly from the five relations using
Gr\"obner bases over $\mathbb Q$.
This proves the desired codimensions and hence \eqref{eq:oct}.
\end{proof}

\subsection{The corrected criterion and minimal lists}
\begin{corollary}\label[corollary]{cor:class}
A list of six integers greater than one occurs for $I_8$ exactly under
the following conditions. Relative to \cite[Proposition 6.11]{BDP}
the only change in the test is deletion of the separate demand for
a multiple of six.
\begin{enumerate}
\item At least three entries are even, at least two are divisible by
three, and each of $4,5,7$ divides at least one entry.
\item None of the following multisets is contained in the list:
\[
 (2,2),\ (3,3),\ (2,4,4),\ (2,5,5),\ (3,5,5),\
 (4,4,4),\ (5,5,5),\ (2,3,7,7).
\]
\item At most three entries come from each of
$\{2,3,6\},\{2,4,5\},\{2,4,7\}$. At most four come from each of
\[
\begin{gathered}
 \{2,3,4,5,11\},\quad \{2,3,4,6,11\},\quad
 \{2,3,4,7\},\quad \{2,3,4,8\},\\
 \{2,3,4,9\},\qquad \{2,3,5,6\},\qquad \{2,3,6,7,11\}.
\end{gathered}
\]
\end{enumerate}
The exact threshold $C_8$ is $7$.
\end{corollary}
\begin{proof}
Compress \eqref{eq:oct} as in \cref{sec:profile}. Among the $28$
rows of positive height, five are the divisibilities in (1).
Three others respectively demand two even entries other than $2$,
one even entry outside $\{2,4\}$, and one multiple of three other
than $3$. These follow from (1) and (2). The other twenty have gcd
one. Each demands an upper bound on the number of entries in its
complement among degrees $\ge2$. Here is the full table, with strings
denoting sets of single digits and $*$ denoting $11$:
\[
\begin{array}{c|l}
\text{maximum}&\text{complements}\\ \hline
0&\varnothing\\
1&2,\ 3\\
2&35,\ 25,\ 24,\ 23\\
3&247,\ 245,\ 237,\ 236,\ 235,\ 234\\
4&2367*,\ 2356,\ 2349,\ 2348,\ 2347,\ 2346*,\ 2345*.
\end{array}
\]
The table is obtained by closing subsets of $\{2,\ldots,10\}$ and
retaining those with no smaller truncated set of equal height.
For each retained monoid of gcd $g$ and least positive element $m$,
check all multiples of $g$ in $[12,12+m)$. They all belong to it,
so addition of $m$ covers every later multiple. The table implies (2) and (3). Conversely the bounds for
$235$ and $234$ follow from the preceding lines. For $237$, four
entries either include both $2$ and $3$, include at least three
sevens and a two, or are all odd. These are excluded by (2), the
bound on $247$, or parity, respectively. This proves equivalence.
If all entries are at least seven, any remaining violation would
require four or more odd entries, or five eights. The former violates
parity and the latter leaves too few multiples of three. Conversely
$(6,6,6,6,420,420)$ violates the bound on $236$ despite satisfying (1).
\end{proof}

\begin{corollary}[Minimal lists]\label[corollary]{cor:lists}
This classification is computer-assisted. In the sense of \cite[Lemma 6.1 and the definition following it]{BDP}
there are exactly eleven minimal octavic lists. They are
\[
\begin{array}{lll}
 (2,3,4,5,6,7)&(2,3,4,5,8,21)&(2,3,4,5,9,14)\\
 (2,3,4,5,10,21)&(2,3,4,6,8,35)&(2,3,4,6,9,35)\\
 (2,3,4,7,8,15)&(2,3,4,7,9,10)&(2,3,4,8,9,35)\\
 (2,3,5,6,9,28)&(2,3,5,6,10,28).&
\end{array}
\]
Five of the thirteen lists in \cite[Proposition 6.12]{BDP} remain
minimal. The other eight are feasible, each a coordinatewise multiple
of a list displayed here.
\end{corollary}
\begin{proof}
We give the exhaustive reductions for the two algorithms in
\texttt{minimal.py}. They share the mathematical criterion and use
different searches. The second requires only the statement of
\cref{cor:class}.

\emph{Monoid search.} Use $C=12$ and $L=420$ in \cref{sec:atoms}.
Discard entries at least $444$, then discard those decomposable in
the intersection of all retained monoids containing the entry. The
remaining $31$ are $2,\ldots,21$ and
\[
 28,\ 30,\ 35,\ 42,\ 60,\ 70,\ 84,\ 105,\ 140,\ 210,\ 420.
\]
Of the $\binom{36}{6}=1\,947\,792$ multisets, $1\,034\,488$ are
feasible. An entry $d$ can be split into $a,d-a$ unless some
\emph{tight} row containing $d$ misses one of these two summands.
Testing all splits for each entry gives the eleven lists.

\emph{Divisor assignment.} Fix the submultiset $s$ of all entries
below $12$. For each divisor $e=2,3,4,5,7$ assign exactly its remaining
quota to distinct large positions, allowing different divisors to use
the same position. Every feasible list admits such an assignment.
Record at each position the lcm $v$ of the assigned divisors, taking
one for an empty assignment. For that position consider all positive
multiples of $v$ greater than one which, when appended to $s$, obey
the small-entry restrictions (2) and (3). Any split into two such
values is valid: either replacement still supplies the assigned hits,
and every other large position stays at least $12$. In particular,
with $w=v\lceil12/v\rceil$, every multiple at least $2w$ splits
off $w$. Keep just the unsplit candidates in $[12,2w)$.
Enumerating the assignments up to permutation and these choices
leaves $840$ distinct feasible lists. See \cref{sec:checks} for the symmetry reduction.
Finally test every split of
every coordinate against the full criterion, including the small
positions. This yields the same eleven lists.

For a direct comparison with \cite[Proposition 6.12]{BDP}, the
eight nonminimal lists there reduce to the displayed ones by a single
coordinate division in each case. In the following table five
unchanged entries are written as a prefix, with order irrelevant:
\[
 \begin{array}{c|c@{\qquad}c|c}
 \text{prefix}&\text{change}&\text{prefix}&\text{change}\\ \hline
 2,3,4,5,8&42\to21 & 2,3,4,7,9&30\to10\\
 2,3,4,5,9&42\to14 & 2,3,4,8,9&210\to35\\
 2,3,4,5,10&42\to21 & 2,3,5,9,14&12\to4\\
 2,3,4,7,8&30\to15 & 2,4,5,8,21&6\to3
 \end{array}
\]
The machine-readable output also supplies a first additive split
for each of these eight lists.
\end{proof}

\subsection{Small orders}\label{sec:small}
For comparison the exact cutoffs in the first six orders are
\[
\begin{array}{c|rrrrrr}
 n&3&4&5&6&7&8\\ \hline
 C_n&1&2&15&15&19&7\\
 4n^3&108&256&500&864&1372&2048
\end{array}
\]
In particular $C_n$ is not monotone. The first five entries follow
from \cite[Propositions 6.2, 6.3, 6.5, 6.7 and 6.9]{BDP}, using
\cref{prop:binaryb}. For $n=3$ the test simply demands a multiple
of four. For $n=4$ the only extra exclusion is degree one, and
$(1,6)$ passes the test. For $n=5$ all extra exclusions involve a
degree at most fourteen. For $n=6$ the remaining forbidden pairs
and triples above fourteen contain at least two odd entries, whereas
three even entries are required. For $n=7$ the forbidden set of
\cite[Proposition 6.9]{BDP} above eighteen is
$\{22,26,28,34,38,46,58\}$. It contains no multiple of six,
so four entries there would leave no room for the two required
multiples of six.

For $n=5,6,7$ the respective boundary witnesses are
\[
 (14,24,24),\qquad (14,14,17,60),\qquad (18,28,28,38,120).
\]
They pass all divisibilities. The first contains the excluded degree
fourteen, the second contains three entries in the forbidden set
containing $14,17$, and the third contains four entries in the
septimic forbidden set. The value at eight is \cref{cor:class}.

\appendix
\section{Reproducing the octavic calculations}\label{sec:checks}

\paragraph{Evaluation points and exact arithmetic.}
Starting with $\xi=71$, update
$\xi\gets48271\xi\bmod2147483647$ before each coefficient. For each
successive group of nine updates take the coefficient of $X^{8-i}Y^i$
to be $\binom8i((\xi\bmod9)-4)$ for $i=0,\ldots,8$ in order.
The vectors in \texttt{relations.json} omit zero coefficients.
The program \texttt{exact.py} verifies ranks modulo $100003$ and
identities over the integers. The points witness injectivity and
need not belong to the section.

\paragraph{Enumeration.}
In \texttt{minimal.py}, permutations preserve the choices of subsets
for the next divisor and commute with the lcm update. We can thus
sort and deduplicate partial vectors after each assignment.
Multiplicity is retained within each vector. The program also tests
the reduction on all $8008$ small submultisets of size at most six.

\paragraph{A further check.}

The script \texttt{independent/check\_lists.py} fixes five entries and
computes the indecomposable completions of the sixth directly.
For a completable prefix let $v$ be the lcm of divisors whose quotas
are still short. The eligible final entries are the multiples of $v$
greater than one that pass the small-entry tests. By the divisor assignment in the proof of \cref{cor:lists}, each
indecomposable large entry lies below $2v\lceil12/v\rceil$.
Taking the union over $v\mid420$ and adjoining $2,\ldots,11$ gives
$34$ possibilities. We can drop $25$, which requires $v=5$ and
splits into $10+15$ since $10$ occurs in no small-entry restriction.
Thus each coordinate of a minimal list lies in the remaining set of
$33$ values. Testing the $\binom{37}{5}=435\,897$ five-entry multisets
and then checking indecomposability in all six positions recovers
the same eleven lists.

\paragraph{Software and AI assistance.}
The driver \texttt{verify\_all.py} checks the certificates and printed
tables. Supplementary checks use SymPy for rational Gr\"obner bases.
OpenAI Codex assisted with developing proofs, including interpolation,
the lower bounds and octavic classification, as well as literature
searches, writing, programming and simulated reviews. These checks
share mathematical inputs and do not constitute formal verification.
The author has personally reviewed the manuscript.

\end{document}